%% file: main.tex
\documentclass[reqno]{amsart}
\pdfoutput=1
\makeatletter
\let\origsection=\section \def\section{\@ifstar{\origsection*}{\mysection}} 
\def\mysection{\@startsection{section}{1}\z@{.7\linespacing\@plus\linespacing}{.5\linespacing}{\normalfont\scshape\centering\S}}
\makeatother        

\usepackage{amsmath,amssymb,amsthm}
\usepackage{mathrsfs}
\usepackage{dsfont}

\usepackage{todonotes}
\usepackage{verbatim}
 
\usetikzlibrary{arrows.meta}

\usepackage{graphicx}
\usepackage[dvipsnames]{xcolor}
\usepackage{tikz}
\usetikzlibrary{arrows}

\usepackage[backref]{hyperref}
\hypersetup{
    colorlinks,
    linkcolor={red!60!black},
    citecolor={green!60!black},
    urlcolor={blue!60!black},
    pdftitle={},
    pdfauthor={}
}

\colorlet{darkishRed}{red!60!black}
\colorlet{darkishBlue}{blue!60!black}
\colorlet{darkishGreen}{green!30!black}
\colorlet{lightishGreen}{green!70!black}

\usepackage[open,openlevel=2,atend]{bookmark}

\usepackage[abbrev,msc-links,backrefs]{amsrefs} 
\usepackage{doi}

\renewcommand{\PrintDOI}[1]{\doi{#1}}

\usepackage[T1]{fontenc}
\usepackage{lmodern}
\usepackage[babel]{microtype}
\usepackage[english]{babel}

\usepackage{geometry}
\numberwithin{equation}{section}
\numberwithin{figure}{section}

\usepackage[shortlabels]{enumitem}

\newcommand{\cA}{\ensuremath{\mathcal{A}}}

\newcommand{\cR}{\ensuremath{\mathcal{R}}}

\let\polishlcross=\l
\def\l{\ifmmode\ell\else\polishlcross\fi}

\def\paragraph#1{
  \noindent\textbf{#1.}\enspace}

\newcommand{\N}{\ensuremath{\mathbb N}}

\makeatletter
\def\moverlay{\mathpalette\mov@rlay}
\def\mov@rlay#1#2{\leavevmode\vtop{   \baselineskip\z@skip \lineskiplimit-\maxdimen
   \ialign{\hfil$\m@th#1##$\hfil\cr#2\crcr}}}
\newcommand{\charfusion}[3][\mathord]{
    #1{\ifx#1\mathop\vphantom{#2}\fi
        \mathpalette\mov@rlay{#2\cr#3}
      }
    \ifx#1\mathop\expandafter\displaylimits\fi}
\makeatother

\DeclareFontFamily{U}  {MnSymbolC}{}
\DeclareSymbolFont{MnSyC}         {U}  {MnSymbolC}{m}{n}
\DeclareFontShape{U}{MnSymbolC}{m}{n}{
    <-6>  MnSymbolC5
   <6-7>  MnSymbolC6
   <7-8>  MnSymbolC7
   <8-9>  MnSymbolC8
   <9-10> MnSymbolC9
  <10-12> MnSymbolC10
  <12->   MnSymbolC12}{}
\DeclareMathSymbol{\powerset}{\mathord}{MnSyC}{180}

\let\epsilon=\varepsilon

\let\rho=\varrho
\let\theta=\vartheta
\let\phi=\varphi

\theoremstyle{plain}
\newtheorem{thm}{Theorem}[section]

\newtheorem{lemma}[thm]{Lemma}

\newtheorem{problem}[thm]{Problem}

\newtheorem*{claim*}{Claim}

\newtheorem{thm-intro}{Theorem}[]
\newtheorem{conj-intro}[thm-intro]{Conjecture}
\newtheorem{question-intro}[thm-intro]{Question}

\theoremstyle{definition}
\newtheorem{definition}[thm]{Definition}

\newtheorem*{example*}{Example}

\makeatletter
\newcommand\thankssymb[1]{\textsuperscript{\@fnsymbol{#1}}}
\makeatother

\begin{document}

\author[M.~Hamann]{Matthias Hamann}
\address{Matthias Hamann, University of Hamburg, Department of Mathematics, Bundesstr. 55, 20146 Hamburg, Germany}
\email{\tt matthias.hamann@math.uni-hamburg.de}

\author[K.~Heuer]{{Karl Heuer}\thankssymb{2}}
\address{Karl Heuer, Technical University of Denmark, Department of Applied Mathematics and Computer Science, Richard Petersens Plads, Building 322, 2800 Kongens Lyngby, Denmark}
\email{\tt karheu@dtu.dk}
\thanks{\thankssymb{2} Funded by Danmarks Frie Forskningsfond (DFF) - grant ID:\ 10.46540/5281-00242B}

\title[]{The consistently oriented double ray is not ubiquitous}



\begin{abstract}
We show that the consistently oriented double ray is not ubiquitous.
That is, we construct a digraph that contains $n$ pairwise disjoint consistently oriented double rays for all $n\in\N$, but that does not contain infinitely many pairwise disjoint consistently oriented double rays.
Moreover, this digraph is locally finite, planar and one-ended.
\end{abstract}

\maketitle

\section{Introduction}
\label{sec:intro}

A graph $H$ is \emph{ubiquitous} if the existence of $n$ pairwise disjoint copies of~$H$ for all $n\in\N$ in a graph $G$ implies that $G$ also contains $\aleph_0$ pairwise disjoint copies of~$H$.
Originally, Halin studied this property with respect to the subgraph relation and proved that both the ray and the double ray are ubiquitous, see \cite{Halin65}*{Satz 1} and \cite{Halin70}*{Satz 3}, respectively.
Later, Andreae \cites{A77,A02} constructed graphs and even trees that are not ubiquitous.
As a consequence, this property was also considered for other relations, such as minors or topological minors instead of subgraphs, see \cites{A79,A80,BEEGHPTI,BEEGHPTII,BEEGHPTIII}.
Particularly for the minor relation, Andreae's conjecture whether all locally finite, connected graphs are ubiquitous is still open.

Much less is known, when it comes to digraphs, where the analogous definition for being ubiquitous applies.
For digraphs only the subdigraph relation has been considered and we stick to that here.
Zuther \cite{Z1997}*{Theorem 2.17} proved that the consistently oriented ray is ubiquitous.
Recently, Gut et al.\ \cite{GKR2024}*{Theorem 1.1} characterised which orientations of the ray are ubiquitous: these are precisely those with only finitely many vertices of in-degree $2$ (or equivalently out-degree $2$).
Gut et al.\ also considered orientations of the double ray and characterised almost completely in \cite{GKR2025}*{Theorem 1.3} which orientations of the double ray are ubiquitous: if the double ray is not consistently oriented, then those with a finite odd number of vertices whose out-degree is not $1$ are ubiquitous.
This leaves the consistently oriented double ray as the only orientation left to be considered.
In fact, they posed the following problem.

\begin{problem}
\cite{GKR2024}*{Problem 1.3}
\label{prob:Ubiquity:doubleRays}
Is the consistently oriented double ray ubiquitous?
\end{problem}

Here, we settle this problem in the negative.

In \cite{HH2026+}, we brought up possible connections between Problem~\ref{prob:Ubiquity:doubleRays} and the  problem whether the disjoint union of the two consistent orientations of the ray is ubiquitous.

\begin{problem}
\cite{HH2026+}*{Problem 1.3}
\label{prob:Ubiquity:antiraysRays}
Is the disjoint union of a consistently forward and a consistently backward oriented ray ubiquitous?
\end{problem}

We will construct one digraph that is a counterexample to both problems.
More precisely, we show the following.

\begin{thm}\label{thm:main}
Neither the consistently oriented double ray nor the disjoint union of both consistent orientations of the ray is ubiquitous.
\end{thm}

In \cite{BCP15}, Bowler et al.\ considered a property that is a variant of being ubiquitous: instead of disjoint copies of~$H$, they considered it for edge-disjoint copies of~$H$.
They proved that any graph that has $n$ edge-disjoint double rays, for every $n\in\N$, also has infinitely many edge-disjoint double rays, see \cite{BCP15}*{Theorem 1}.
They also posed the following problem.

\begin{problem}
\label{prob:BCP}
\cite{BCP15}*{Problem 30}
Is it true that if a directed graph has arbitrarily many pairwise edge-disjoint double rays, then it has infinitely many pairwise edge-disjoint double rays?
\end{problem}

The digraph that we use to prove Theorem~\ref{thm:main} does not directly lead to a negative solution of that problem, but slight modifications of it will allow us to also settle this problem in the negative, see Theorem~\ref{thm:Edge:FormalMain}.

\medskip

This paper is structured as follows.
After introducing some terminology in Section~\ref{sec:prelims}, we construct the counterexample in Section~\ref{sec:digraph}.
In Section~\ref{sec:proof}, we verify some properties of the counterexample within Theorem~\ref{thm:FormalMain}, which will directly imply our main result and thus settle Problems~\ref{prob:Ubiquity:doubleRays} and \ref{prob:Ubiquity:antiraysRays} in the negative.
In Section~\ref{sec:EdgeUbiquity}, we slightly adapt the counterexample to also yield a negative solution to Problem~\ref{prob:BCP}.
In Section~\ref{sec:further}, we briefly mention two further problems solved by our counterexample.

\subsection*{Independent work}
During the final stage of our work, we learned about the preprint by Uyar~\cite{Uyar} from the 17th of December 2026, which contains a proof of Theorem~\ref{thm:main} and also provides a Lean formalization and verification.
We found our proof presented here independently of his work and additionally solve Problem~\ref{prob:BCP}.

\section{Preliminaries}
\label{sec:prelims}

For general facts and notation regarding graphs we refer the reader to~\cite{diestel}, regarding digraphs in particular to~\cite{bang-jensen}.

For $n \in \mathbb{N}$ we define $[n] := \{ 1, 2, \ldots, n \}$.

A digraph is \emph{weakly connected} if its underlying undirected graph is connected.
We call a directed path a \emph{dipath} for short.
For a dipath $P$ and two vertices $a, b$ on~$P$ such that $b$ is reached from $a$ via~$P$, we define $aPb$ as the subdipath of~$P$ starting at~$a$ and ending in~$b$.
Given vertex sets $A$ and $B$, we call a dipath $P$ an \emph{$A$--$B$ dipath} if $P$ starts at a vertex of~$A$, ends at a vertex of~$B$ and is internally disjoint from $A \cup B$.
For subdigraphs $H, K$ of a digraph $D$, we shall simply write $H$--$K$ dipath instead of $V(H)$--$V(K)$ dipath.

The \emph{out-neighbours} (resp.\ \emph{in-neighbours}) of a vertex $v$ of a digraph~$D$ are those vertices $u$ for which $vu$ (resp.\ $uv$) is an edge of~$D$.
The \emph{in-} and \emph{out-degree} of a vertex are the cardinalities of the in- and out-neighbourhood.
A digraph is \emph{locally finite} if all in- and out-degrees are finite.

We call a weakly connected digraph where each vertex has in- and out-degree $1$ except one vertex $v$ which has in-degree (resp.\ out-degree) $0$ and out-degree (resp.\ in-degree) $1$ a \emph{ray} (resp.\
\emph{anti-ray}).
A \emph{tail} of a ray~$R$ is a subray of~$R$.
Similarly, we shall also call a subanti-ray of an anti-ray $A$ a tail of~$A$.
An infinite, weakly connected digraph where each vertex has in- and out-degree $1$ is a \emph{(consistently oriented) double ray}.
Whenever we talk about first, last, previous, etc.\ edges or vertices regarding an ordering of a dipath, ray, anti-ray or double ray $P$, we consider it with respect to the natural order induced by the edge directions of~$P$.
Dipaths, rays and anti-rays are \emph{internally disjoint} if the only vertices they have in common are the starting or end vertices.

Let $Q$ and $R$ be rays or anti-rays in a digraph $D$.
We write $Q\leq R$ if there are infinitely many pairwise disjoint $Q$--$R$ dipaths and we write $Q \sim R$ if $Q \leq R$ and $R \leq Q$.
Then $\leq$ is a preorder on the set of rays and anti-rays in~$D$ and $\sim$ is an equivalence relation on that set.
The equivalence classes of $\sim$ are the \emph{ends} of~$D$.

\section{The counterexample}
\label{sec:digraph}

In this section, we will first construct the digraph $D$ that will be used to prove Theorem~\ref{thm:main} in Section~\ref{sec:proof}.
Then, we will see in Lemma~\ref{lem:D:assumptionsForUbiquity} that this digraph contains $n$ pairwise disjoint double rays for all $n\in\N$.

Let us fix some notation that we use for defining the digraph that will be used to prove Theorem~\ref{thm:main}.
For every $s\geq 0$, we set $C_s:=\lfloor s/2\rfloor+2$ and $M_s:=C_s(C_s+1)/2$.
For $a\in[C_s]$, we denote by $a^+$ and $a^-$ its successor and predecessor in the natural cyclic ordering of that set.
For $a\in\N$, set $b(a):=\max\{2a-4,0\}$.
So for every $s\geq 0$, we have $a\in [C_s]$ if and only if $s\geq b(a)$.
For every $a\in\N$ and $s\geq b(a)$, we set
\[
N_a(s):=a+\sum_{t=b(a)}^{s-1}(M_t-a).
\]

\begin{definition}\label{def:D}
We define a digraph $D$ on the vertex set $\{v_k^{a,j}\mid a,j,k\in\N, j\in[a], k\geq a\}$.
The edges now belong to the following classes:
\begin{enumerate}[label = {\rm (\roman*)}]
    \item\label{itm:def:D:1} for all $a,j,k\in\N$ with $j\in[a]$ and $k\geq a$, the digraph $D$ contains the edges $v_{k+1}^{a,j}v_k^{a,j}$;
    \item\label{itm:def:D:2} for every even $s\geq 0$, we add, for every $a\in [C_s]$, the edges
    \begin{enumerate}[label = {\rm (\Alph*)}]
        \item\label{itm:def:D:2A} $v_k^{a,j}v_k^{a,j+1}$ for all $j \in [a-1]$ and all $N_a(s)\leq k< N_a(s+1)$;
        \item\label{itm:def:D:2B} $v_{N_a(s)+d}^{a,a}v_{N_{a^+}(s)+a+d}^{a^+,1}$ for all $0\leq d<M_s-a-a^+$;
        \item\label{itm:def:D:2C} $v_{N_a(s+1)-i}^{a,a}v_{N_a(s+1)+i-1}^{a,a}$ for all $i\in[a^+]$;
    \end{enumerate}
    \item\label{itm:def:D:3} for every odd $s\geq 1$, we add, for every $a\in[C_s]$, the edges
    \begin{enumerate}[label = {\rm (\Alph*$'$)}]
        \item\label{itm:def:D:3A} $v_k^{a,j}v_k^{a,j-1}$ for all $1\neq j\in[a]$ and all $N_a(s)\leq k< N_a(s+1)$;
        \item\label{itm:def:D:3B} $v_{N_a(s)+d}^{a,1}v_{N_{a^-}(s)+a+d}^{a^-,a^-}$ for all $0\leq d<M_s-a-a^-$;
        \item\label{itm:def:D:3C} $v_{N_a(s+1)-i}^{a,1}v_{N_a(s+1)+i-1}^{a,1}$ for all $a\geq 2$ and all $i\in [a-1]$, and $v_{N_1(s+1)-i}^{1,1}v_{C_s+i}^{C_s+1,1}$ for all $i\in [C_s]$.
    \end{enumerate}
\end{enumerate}
\end{definition}

\input{Dp-macros.tex}
\input{fig-D-7rounds.tex}

\begin{figure}[tp]
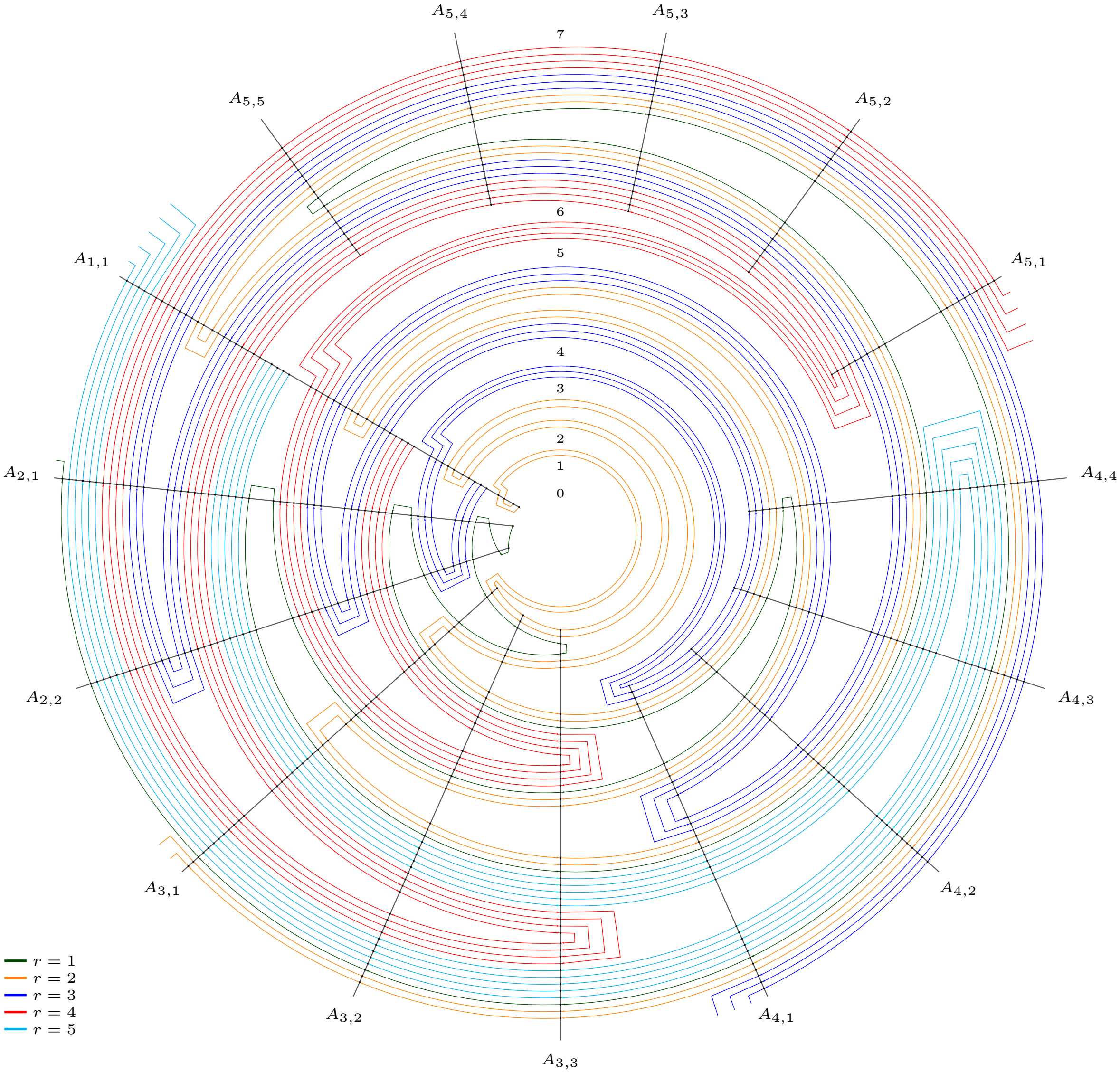

\centering
\ceDrawDSevenRnds{x=.95mm,y=.95mm}
\caption{The digraph $D$ drawn for the rounds $0,\ldots,7$.
The anti-rays $A_{a,j}$ are in grey and the rays $R_{r,i}$ are in different colours with a common colour for fixed~$r$.}
\label{fig:D:8Rounds}
\end{figure}

According to \ref{itm:def:D:1}, the vertices $\ldots,v_{a+2}^{a,j},v_{a+1}^{a,j},v_a^{a,j}$ form an anti-ray in~$D$ and we denote it by~$A_{a,j}$.

We say that a vertex $v_k^{a,j}$ \emph{lies in round} $s$ if $s\geq b(a)$ and $N_a(s)\leq k<N_a(s+1)$.
An edge \emph{lies in round} $s$ if both its incident vertices lie in round~$s$.
An edge \emph{lies between rounds} $s$ and $s+1$ if one of its incident vertices lies in round~$s$ and the other lies in round $s+1$.
Note that every edge either lies in a round $s$ or lies between two rounds $s$ and $s+1$ by the definition of the edges and it follows from the definition of~$D$ that the vertices on an anti-ray $A_{a,j}$ that lie in a round~$s$ induce a dipath.
Figure~\ref{fig:D:8Rounds} shows the first 8 rounds of~$D$.
Note that this drawing can be extended round by round to see that $D$ is planar.

It follows from the definition of the edges, that every vertex has at most one edge from \ref{itm:def:D:2} and \ref{itm:def:D:3} going into that vertex and a unique edge from \ref{itm:def:D:2} and \ref{itm:def:D:3} going out of that vertex.
In particular, $D$ is locally finite.
Removing the edges on the anti-rays $A_{a,j}$ results in pairwise disjoint rays.
We denote these rays by $R_{r,i}$ for $r,i\in \N$ with $i\in[r]$, where, for $r\geq 2$, the ray $R_{r,i}$ starts at vertex $v^{1,1}_k$ with $k=N_1(b(r))+r-i$, and the ray $R_{1,1}$ starts at vertex $v^{2,1}_2$.
The edges on rays $R_{r,i}$ that lie between rounds are \emph{turning edges}.
Note that $A_{a,j}$ and $R_{a,i}$ are disjoint for all $i,j\in[a]$ and that, similar as for the anti-rays $A_{a,j}$, also the vertices on a ray $R_{r,i}$ that lie in a round~$s$ induce a dipath.

\begin{lemma}
\label{lem:D:assumptionsForUbiquity}
The digraph $D$ is locally finite, planar and one-ended.
Furthermore, for every $n\in\N$, the digraph~$D$ contains $n$ pairwise disjoint double rays.
\end{lemma}

\begin{proof}
We already saw that $D$ is locally finite and planar.
For every vertex of round $s\geq 2$, there is one dipath from that vertex to~$A_{1,1}$ and one dipath from $A_{1,1}$ to that vertex, both with all their vertices in round~$s$.
Consequently, every ray and every anti-ray is equivalent to~$A_{1,1}$ and thus $D$ is one-ended.

Now, we want to construct $n$ pairwise disjoint double rays in~$D$.
For this, we take the anti-rays $A_{n+1,1},\ldots,A_{n+1,n}$ and the rays $R_{n+1,1},\ldots,R_{n+1,n}$, and join them within an even round $s\geq 2n$ via suitable disjoint dipaths to become disjoint double rays.
We can extract such dipaths e.g.\ from $\bigcup^n_{i=1} A_{n+2,i} \cup R_{n, i}$.
\end{proof}

\section{Proof of the main result}
\label{sec:proof}

In this section, we will prove the following theorem, which will directly imply Theorem~\ref{thm:main}.

\begin{thm}\label{thm:FormalMain}
There exists a locally finite, planar, one-ended digraph that contains $n$ pairwise disjoint double rays for all $n\in\N$ but for every ray $R$ there exists $n_R\in\N$ such that there are at most $n_R$ pairwise disjoint anti-rays that are disjoint from~$R$.
\end{thm}

Before we prove Theorem~\ref{thm:FormalMain}, we first prove several lemmas.
Most of them only make precise statements about the edges between rounds but one of them also shows that all anti-rays that are disjoint from a fixed ray must have all but finitely many of their vertices in the set $\cA_a$ for some $a\in\N$, where $\cA_a$ denotes the set of vertices on the anti-rays $A_{a,j}$ for all $j\in[a]$.
Then, in order to conclude Theorem~\ref{thm:FormalMain}, we just have to show that for distinct anti-rays disjoint from a fixed ray, almost all their vertices lie in the same~$\cA_a$.

Analogously to $\cA_a$, we denote by~$\cR_r$, for every $r\in\N$, the set of vertices on the rays $R_{r,i}$ for all $i\in[r]$.

\begin{lemma}
\label{lem:main:3}
Let $R$ be a ray and $A$ be an anti-ray in~$D$ such that $A$ and $R$ are disjoint, $R$ contains an edge $e$ from round $s$ to $s+1$, and $A$ contains a first edge $f$ from round $s+1$ to~$s$.
Then there is no turning edge on the tail of~$A$ ending with the edge~$f$, that is, there is no edge on that tail from round $t$ to $t+1$ for any $t>s$.
\end{lemma}

\begin{proof}
Let $A'$ be the tail of~$A$ with last edge~$f$ and let us suppose that there is a turning edge on~$A'$.
Then there exists a round $t>s+1$ such that the last turning edge $f_1$ on~$A'$ lies between rounds $t-1$ and~$t$.
So the next edge that does not lie in round~$t$ is an edge $f_2$ between round $t$ and round~$t-1$ and $f_2$ is the last edge on~$A'$ with this property.
So the subdipath of~$A'$ between $f_1$ and~$f_2$ lies entirely in round~$t$.
Since each round is finite, there must be a second edge on~$A'$ from round~$t$ to round $t-1$ that lies in the infinite component of $A'-f_2$.
Let $f_3$ be the first such edge.
There exists a dipath $P$ within round~$t$ from the initial vertex $x$ of~$f_2$ and to the initial vertex $y$ of~$f_3$ such that $P$ together with $yA'x$ is a closed curve in the plane and $f_2$ points from the boundary into the inner face~$F_1$: since the edges in a common round either are all oriented either always clockwise or always anticlockwise, the vertex distinct from~$x$ that is incident with~$f_2$ lie in the inner face.
So the second vertex of the subdipath $Q$ of~$A'$ from~$x$ to the end vertex of~$A'$ lies in~$F_1$ and hence $Q$ cannot leave the inner face~$F_1$ via inner vertices of~$P$ as $x$ is its only vertex in round~$t$ and all vertices in smaller rounds on that closed curve are vertices of the tail of~$A$ ending in~$x$.
In particular, the end vertex of~$Q$ in round~$s$ lies in~$F_1$.
As neither $P$ nor $yA'x$ contains any vertex of rounds $0,\ldots,s$, which form a weakly connected subdigraph, also the edge $e$ and the vertex $v^{1,1}_1$ must lie in~$F_1$.
Note that $F_1$ only contains finitely many vertices.
Let $R'$ be the tail of~$R$ whose first edge is~$e$.
Since $R'$ is infinite, it must leave~$F_1$.
As $R'$ cannot leave $F_1$ via vertices on $yA'x$, it leaves $F_1$ via internal vertices of~$P$.
Let $a\in\N$ such that $\cA_a$ contains the vertices incident with~$f_2$.
Then the edge $f_3$ cannot have its incident vertices either in $\cA_a\cup \cA_{a^-}$, if $t$ is even, or in $\cA_a\cup \cA_{a^+}$, if $t$ is odd, as otherwise either the subdipath of~$A'$ with first edge $f_1$ and last edge~$f_2$ separates $y$ from round $t+1$ in the subdigraph induced by the rounds $t,t+1,\ldots$ or no vertex on~$P$ has out-neighbours in the outer face and thus $R'$ cannot cross~$P$. It is easy to see that $f_1$ cannot have its incident vertices in~$\cA_a$, either.
This implies that the ray $R_{r,i}$ that contains $x$ must meet the anti-ray $A_{a',j}$ that contains~$f_3$, since we have $|a-r|\equiv1\mod C_t$ by the choice of~$x$.

Let $f_4$ be an edge between rounds $t+1$ and~$t$ that is the last one with this property before~$f_3$ and let $Q_1$ be the subdipath of~$A$ with $f_4$ as its first edge and $f_3$ as its last edge.
Then all inner vertices of~$Q_1$ lie in round~$t$.
Let $Q_2$ be the maximal subdipath of~$R_{r,i}$ in round~$t$ starting at~$x$.
Then the dipaths~$Q_1$ and~$Q_2$ must meet.
Let $Q_2'$ be the initial $x$--$Q_1$ subdipath of~$Q_2$.
Then the inner face~$F_2$ of the closed curve induced by~$Q_2'$ and $Q_1yA'x$ must contain~$F_1$; in fact we enlarge the inner face exactly by the inner face of the closed curved induced by $P\cup Q_2'\cup Q_1$.
Since all out-neighbours of inner vertices of~$Q_2'$ lie in~$F_2$, the ray $R'$ must stay in~$F_2$, which is impossible as $R'$ is infinite but~$F_2$ contains only finitely many vertices.
\end{proof}

\begin{lemma}
\label{lem:main:2}
Let $R$ be a ray and $A$ be an anti-ray in~$D$ such that $A$ and $R$ are disjoint, $R$ contains an edge $e$ from round $s$ to $s+1$ for some $s\geq 2$, and $A$ contains a first edge $f$ from round $s+1$ to~$s$.
Then there exists $a \in \N$ such that, for every $t\geq s$, every edge from round $t+1$ to~$t$ on the tail $A'$ of~$A$ ending with~$f$ has all its incident vertices in~$\cA_a$.
Furthermore, all vertices of~$A'$ lie in~$\cA_a$.
\end{lemma}

\begin{proof}
Let $A'$ be the tail of~$A$ with last edge~$f$ and let $t\geq s$.
First, we note that $A'$ contains no turning edge by Lemma~\ref{lem:main:3}.
So there exists a unique edge $f'$ between rounds $t$ and $t+1$.
Let $f''$ be the previous edge of~$A'$ that lies between rounds.
It must lie between rounds $t+2$ and $t+1$.
Let us suppose that the incident vertices for~$f'$ lie in~$\cA_a$ and those for~$f''$ lie in~$\cA_b$ for $a\neq b$.
For the edge on~$A_{a,1}$ (on~$A_{a,a}$) between rounds $t+1$ and~$t$ if $t$ is even (odd, respectively) there exists a unique turning edge $e'$ with its incident vertices not on~$A_{a,1}$ (on~$A_{a,a}$) that lies on a common face boundary.
Let $u_1,\ldots,u_k$ be the sequence of vertices on that face boundary that lie in round $t+1$.
Since the ray $R_{a,i}$ that contains~$e'$ meets the subdipath $P$ of~$A'$ with first edge~$f''$ and last edge~$f'$, it contains a subdipath $Q$ such that $Q\cup P$ together with the vertices $u_1,\ldots,u_k$ and the edges between them contain a closed curve.
Its inner face contains $v_1^{1,1}$ and only finitely many other vertices.
Note that the starting vertex of every edge from the boundary of that face into the outer face must either lie on~$P$ or be~$u_{k-1}$.
The maximal subdipath of~$R$ whose first edge is~$e$ and that is contained in the inner face together with its boundary cannot contain any of these vertices.
This contradicts that $R$ contains infinitely many vertices but there are only finitely many in the inner face.
Thus, the incident vertices of~$f''$ lie in~$\cA_a$, too.

Note that if the subdipath of~$A'$ in round $t+1$ contains vertices outside of~$\cA_a$, then this subdipath together with all vertices in~$\cA_a$ in round $t+1$ and the edges between them contains a closed curve, where we can apply an analogous argument to conclude that $R$ must stay in the inner face, which is impossible.
\end{proof}

\begin{lemma}
\label{lem:main:1}
Let $R$ be a ray and $A$ be an anti-ray in~$D$ such that $A$ and $R$ are disjoint, $R$ contains an edge $e$ from round $s$ to $s+1$ for some $s\geq 2$, and $A$ contains an edge $f$ from round $s+1$ to~$s$.
Let $e'$ be the last edge on~$R$ from round $s$ to $s+1$ and let $f'$ be the first edge on~$A$ from round $s+1$ to~$s$.
Then there exists $a \in \N$ such that $e'$ lies on some $R_{a,i}$ and $f'$ lies on some $A_{a,j}$.
\end{lemma}

\begin{proof}
Let us suppose that there are $a\neq r\in\N$ such that $e'$ lies on some $R_{r,i}$ and $f'$ lies on some $A_{a,j}$.
By Lemma~\ref{lem:main:2}, the anti-ray $A$ contains in round $s+1$ only vertices of~$\cA_a$.
So no vertex in round~$s+1$ that can be reached from the end vertex $x$ of~$e'$ without meeting $A'$ first is incident with a turning edge from round $s+1$ to $s+2$.
Thus, after passing~$e'$, the ray $R$ must leave round~$s+1$ through an edge to round~$s$, which contradicts the choice of~$e'$.
\end{proof}

Now we are ready to prove Theorem~\ref{thm:FormalMain}.

\begin{proof}[Proof of Theorem~\ref{thm:FormalMain}]
The digraph $D$ is locally finite, planar and one-ended and contains $n$ pairwise disjoint double rays for all $n\in\N$ by Lemma~\ref{lem:D:assumptionsForUbiquity}.

Let $R$ be a ray and $A$ an anti-ray in~$D$ that are disjoint.
As all rounds are finite, there exists $s\geq 2$ such that both $A$ and~$R$ contain edges between rounds $s$ and $s+1$.
By Lemma~\ref{lem:main:2}, all but finitely many vertices of~$A$ lie in~$\cA_a$ for some $a\in\N$.
Thus, all last turning edges on~$R$ between rounds $t$ and $t+1$ for all $t\geq s$ have their incident vertices in~$\cR_a$ by Lemma~\ref{lem:main:1}.
Then in return Lemma~\ref{lem:main:1} together with Lemma~\ref{lem:main:2} also implies that for every anti-ray $A'$ disjoint from~$R$ all but finitely many vertices of~$A'$ lie in~$\cA_a$.
Since there are at most $a$ edges from round $k+1$ to~$k$ for all sufficiently large~$k$ whose incident vertices lie in~$\cA_a$, there are at most $a$ pairwise disjoint anti-rays that are disjoint from~$R$.
\end{proof}

\section{Edge-disjoint double rays}
\label{sec:EdgeUbiquity}

In this section, we settle the problem by Bowler, Carmesin and Pott, Problem~\ref{prob:BCP}, in the negative.
In order to do that, we modify the digraph $D$ slightly and obtain a new digraph $D'$ such that disjoint double rays in~$D$ induce edge-disjoint double rays in~$D'$ and vice versa.

\begin{thm}
\label{thm:Edge:FormalMain}
There exists a locally finite, planar, one-ended digraph that contains $n$ pairwise edge-disjoint double rays for all $n\in\N$ but for every ray $R$ there exists $n_R\in\N$ such that there are at most $n_R$ pairwise edge-disjoint anti-rays that are disjoint from~$R$.
\end{thm}

\begin{proof}
Let $D'$ be the digraph obtained from $D$ by replacing every vertex~$u$ by two vertices $u^-$ and $u^+$ and every edge $uv$ by the edge $u^+v^-$.
We also add all edges of the form $u^-u^+$ for $u\in V(D)$ and thereby obtain the digraph~$D'$.
Every vertex of~$D'$ has either a unique out-neighbour or a
unique in-neighbour.
Thus, disjoint dipaths in~$D$ induce edge-disjoint dipaths in~$D'$ and edge-disjoint dipaths in~$D'$ induce internally disjoint dipaths in~$D$.
Let $R'$ be a ray in~$D'$ and let $R$ be the ray of~$D$ induced by~$R'$.
Let $n_R$ be the value from Theorem~\ref{thm:FormalMain}.
If there were $n_R+1$ pairwise disjoint anti-rays in~$D'$ that are pairwise disjoint from~$R'$, then they induce $n_R+1$ pairwise internally disjoint anti-rays in~$D$ that are pairwise disjoint from~$R$, which contradicts the choice of~$n_R$ as deleting the last vertices of all those anti-rays in~$D$ leads to pairwise disjoint ones.
Obviously, $D'$ is locally finite and one-ended.
It is planar since every vertex of~$D$ has in- and out-degree at most~$2$ and since in the planar embedding of~$D$ as in Figure~\ref{fig:D:8Rounds}, for each vertex, the in- and out-going edges do not alternate, when looked at their cyclic order in the plane.
So inserting the edge $u^-u^+$ can be thought of as stretching the vertex $u$ in the drawing of~$D$.
\end{proof}

We note that Theorem~\ref{thm:Edge:FormalMain} not only solves Problem~\ref{prob:BCP} but also the version of Problem~\ref{prob:Ubiquity:antiraysRays} for edge-disjoint double rays.

\section{Further remarks}
\label{sec:further}

For the sake of completeness, let us mention two other problems here, which are also answered by Theorem~\ref{thm:FormalMain}.

In \cite{HH2024+}*{Problem 4.2}, we have asked whether the disjoint union of a ray and an anti-ray is ubiquitous under the additional condition that all considered rays and anti-rays belong to a common end.
Theorem~\ref{thm:FormalMain} resolves this problem negatively since the constructed digraph is one-ended.

In \cite{HH2026+}, we have asked the following:

\begin{problem}\cite{HH2026+}*{Problem 5.2}
Let $m\geq 1$.
If a digraph contains for all $n\in\N$ a set of $m$ rays and $n$ anti-rays that are pairwise disjoint, does it contain a set of $m$ rays and infinitely many anti-rays that are pairwise disjoint?
\end{problem}

This problem also has a negative answer, which follows immediately from Theorem~\ref{thm:FormalMain}.

\section*{Statement of AI use}

The digraph $D$ was obtained as part of an infinite family of counterexamples to Problem~\ref{prob:Ubiquity:doubleRays} by Claude Opus 5.5.
Instead of working through the proof that Claude Opus 5.5 wrote, we came up with our own as presented in this paper.
The figure was made by Claude Opus 5.5.

\bibliographystyle{amsplain}
\bibliography{Ubiquity}

\end{document}

%% file: Dp-macros.tex
\tikzset{ceDp/.style={every node/.style={font=\tiny,inner sep=1pt},
	ray/.style={blue!80!black,line width=.25pt},
	anti/.style={red!80!black,line width=.4pt}},
	ceDpGrey/.style={anti/.style={gray!70!black,line width=.4pt}}}
\colorlet{ceDpCol1}{darkishGreen}\colorlet{ceDpCol2}{orange}\colorlet{ceDpCol3}{blue}
\colorlet{ceDpCol4}{red}
\colorlet{ceDpCol5}{cyan}
\definecolor{ceDpCol6}{HTML}{999933}
\definecolor{ceDpCol7}{HTML}{AA4499}
\newcommand{\ceDpSetRGB}[1]{%
	\extractcolorspec{ceDpCol#1}\ceSspec \expandafter\convertcolorspec\ceSspec{rgb}\ceSrgb
	\expandafter\ceDpSetRGBi\ceSrgb\relax{#1}}
\def\ceDpSetRGBi#1,#2,#3\relax#4{\expandafter\def\csname ceDpRGB#4\endcsname{#1 #2 #3}}
\ceDpSetRGB{1}\ceDpSetRGB{2}\ceDpSetRGB{3}\ceDpSetRGB{4}\ceDpSetRGB{5}\ceDpSetRGB{6}\ceDpSetRGB{7}
\newcommand{\ceDpColour}[1]{%
	\tikzset{ray/.style={ceDpCol#1,line width=.25pt}}\edef\ceDpHeadRGB{\csname ceDpRGB#1\endcsname}}
\def\ceDpHeadRGB{0 0 .8}
\newcommand{\ceDpLegend}[3][7]{%
	\foreach \cer in {1,...,#1}{%
		\draw[color=ceDpCol\cer,line width=1pt] (#2,#3+5.4-5.4*\cer) -- ++(7,0);
		\node[anchor=west,font=\tiny] at (#2+8,#3+5.4-5.4*\cer) {$r=\cer$};}}
\makeatletter
\newdimen\ceSdang \newdimen\ceSdstep \newdimen\ceSdrad \newdimen\ceSdnext \newdimen\ceSdend \newdimen\ceSdp
\newdimen\ceSdu \newdimen\ceSdv \newdimen\ceSdw \newdimen\ceSdx \newdimen\ceSdy
\newdimen\ceSdhx \newdimen\ceSdhy \newdimen\ceSdtx \newdimen\ceSdty \newdimen\ceSdpx \newdimen\ceSdpy
\newcount\ceScx \newcount\ceScxt \newcount\ceScy \newcount\ceScm \newcount\ceScn
\newif\ifceDpHeads \ceDpHeadstrue
\def\ceDpHa{.42335}\def\ceDpHb{.87865}\def\ceDpHc{.31951}\def\ceDpHd{.55914}
\def\ceDpHead{%
	\ifceDpHeads
		\pgfmathatantwo@{\strip@pt\ceSdhy}{\strip@pt\ceSdhx}\let\ceSha\pgfmathresult
		\pgfmathcos@{\ceSha}\ceSdhx=\pgfmathresult\p@
		\pgfmathsin@{\ceSha}\ceSdhy=\pgfmathresult\p@ 
		\ceSdtx=\ceSdx \advance\ceSdtx by -\ceDpHa\ceSdhx
		\ceSdty=\ceSdy \advance\ceSdty by -\ceDpHa\ceSdhy
		\ceDpBp{\ceSdtx}{\ceSdty}\ceShtip
		\ceDpBp{\ceSdtx-\ceDpHb\ceSdhx-\ceDpHc\ceSdhy}{\ceSdty-\ceDpHb\ceSdhy+\ceDpHc\ceSdhx}\ceShleft
		\ceDpBp{\ceSdtx-\ceDpHd\ceSdhx}{\ceSdty-\ceDpHd\ceSdhy}\ceShnotch
		\ceDpBp{\ceSdtx-\ceDpHb\ceSdhx+\ceDpHc\ceSdhy}{\ceSdty-\ceDpHb\ceSdhy-\ceDpHc\ceSdhx}\ceShright
		\ceDpAddHead
	\fi}
\expandafter\in@\expandafter{\expandafter,\pgfsysdriver,}{,pgfsys-pdftex.def,pgfsys-luatex.def,pgfsys-xetex.def,%
	pgfsys-dvipdfmx.def,}
\ifin@
	\def\ceDpBp#1#2#3{%
		\ceSdpx=\dimexpr#1\relax \ceSdpx=\strip@pt\ceSdpx\pgf@xx
		\ceSdpy=\dimexpr#2\relax \ceSdpy=\strip@pt\ceSdpy\pgf@yy
		\edef#3{\number\numexpr\ceSdpx*99627/65536000\relax\space\number\numexpr\ceSdpy*99627/65536000\relax}}
	\def\ceDpAddHead{%
		\xdef\ceSheads{\ceSheads\ceShtip\space m \ceShleft\space l \ceShnotch\space l \ceShright\space l h }}
	\def\ceDpFillHeads{\ifx\ceSheads\empty\else\pgfsys@invoke{q \ceDpHeadRGB\space rg .01 0 0 .01 0 0 cm \ceSheads f Q}\fi}
\else
	\def\ceDpBp#1#2#3{%
		\ceSdpx=\dimexpr#1\relax \ceSdpy=\dimexpr#2\relax \edef#3{(\strip@pt\ceSdpx,\strip@pt\ceSdpy)}}
	\def\ceDpAddHead{\xdef\ceSheads{\ceSheads\ceShtip--\ceShleft--\ceShnotch--\ceShright--cycle }}
	\def\ceDpFillHeads{\ifx\ceSheads\empty\else\fill[ray] \ceSheads;\fi}
\fi
\def\ceDpSpiral{%
	\ceScn=\numexpr\ceScxt-\ceScx\relax
	\ceSdstep=\ceDpD pt
	\ifnum\ceScn<\z@ \ceScn=-\ceScn \ceSdstep=-\ceSdstep \fi
	\ceSdang=\ceDpD pt \multiply\ceSdang by \numexpr\ceScx-1\relax \advance\ceSdang by \ceDpA pt
	\ceSdp=3.1415927\ceSdstep \divide\ceSdp by 540 
	\ceSdend=\ceSdrad \advance\ceSdend by \p@
	\pgfmathcos@{\strip@pt\ceSdang}\let\ceSca\pgfmathresult
	\pgfmathsin@{\strip@pt\ceSdang}\let\ceSsa\pgfmathresult
	\ceDpPiece}
\def\ceDpPiece{%
	\advance\ceSdang by \ceSdstep
	\pgfmathcos@{\strip@pt\ceSdang}\let\ceScb\pgfmathresult
	\pgfmathsin@{\strip@pt\ceSdang}\let\ceSsb\pgfmathresult
	\advance\ceScn by \m@ne
	\ifnum\ceScn=\z@ \ceSdnext=\ceSdend \else \ceSdnext=\ceSdend \advance\ceSdnext by -\ceSdrad
		\divide\ceSdnext by \numexpr\ceScn+1\relax \advance\ceSdnext by \ceSdrad \fi
	\ceSdu=\ceSdnext \advance\ceSdu by -\ceSdrad \divide\ceSdu by 3 
	\ceSdv=\strip@pt\ceSdp\ceSdrad \ceSdw=\ceSdrad \advance\ceSdw by \ceSdu
	\ceSdx=\ceSca\ceSdw \advance\ceSdx by -\ceSsa\ceSdv
	\ceSdy=\ceSsa\ceSdw \advance\ceSdy by \ceSca\ceSdv
	\edef\ceSfirst{(\strip@pt\ceSdx,\strip@pt\ceSdy)}%
	\ceSdv=\strip@pt\ceSdp\ceSdnext \ceSdw=\ceSdnext \advance\ceSdw by -\ceSdu
	\ceSdx=\ceScb\ceSdw \advance\ceSdx by \ceSsb\ceSdv
	\ceSdy=\ceSsb\ceSdw \advance\ceSdy by -\ceScb\ceSdv
	\edef\ceSsecond{(\strip@pt\ceSdx,\strip@pt\ceSdy)}%
	\ceSdx=\ceScb\ceSdnext \ceSdy=\ceSsb\ceSdnext
	\xdef\ceSpath{\ceSpath .. controls \ceSfirst\space and \ceSsecond\space .. (\strip@pt\ceSdx,\strip@pt\ceSdy)}%
	\ifnum\ceScn=\z@
		\ceSdhx=\ceScb\ceSdu \advance\ceSdhx by -\ceSsb\ceSdv
		\ceSdhy=\ceSsb\ceSdu \advance\ceSdhy by \ceScb\ceSdv
		\ceDpHead
	\fi
	\ceSdrad=\ceSdnext \let\ceSca\ceScb \let\ceSsa\ceSsb
	\ifnum\ceScn>\z@ \expandafter\ceDpPiece\fi}
\def\ceDpRaysEdges#1#2{%
	\ceScxt=\numexpr\ceScx+(#2)\relax \ceScy=\ceScxt
	\ifnum\ceScxt>#1 \ceScxt=\numexpr\ceDpN+1\relax \ceScy=\@ne \fi
	\ifnum\ceScxt<\@ne \ceScxt=\numexpr#1-\ceDpN\relax \ceScy=#1 \fi
	\ceDpSpiral \ceScx=\ceScy \advance\ceScm by \m@ne
	\ifnum\ceScm>\z@ \def\ceSnext{\ceDpRaysEdges{#1}{#2}}\else\let\ceSnext\relax\fi \ceSnext}
\newcommand{\ceDpRays}[4]{%
	\foreach \cex/\cel/\cem in {#4}{%
		\ceScx=\cex \ceScm=\cem
		\ceSdrad=\ceDpR pt \advance\ceSdrad by #1pt \advance\ceSdrad by \cel pt
		\ceSdang=\ceDpD pt \multiply\ceSdang by \numexpr\ceScx-1\relax \advance\ceSdang by \ceDpA pt
		\pgfmathcos@{\strip@pt\ceSdang}\ceSdx=\pgfmathresult\ceSdrad
		\pgfmathsin@{\strip@pt\ceSdang}\ceSdy=\pgfmathresult\ceSdrad
		\xdef\ceSpath{(\strip@pt\ceSdx,\strip@pt\ceSdy)}\global\let\ceSheads\empty
		\ceDpRaysEdges{#2}{#3}\draw[ray] \ceSpath; \ceDpFillHeads}}
\def\ceDpLast#1#2#3#4{%
	\pgfmathcos@{#3}\ceSdx=\pgfmathresult\p@ \ceSdx=#4\ceSdx
	\pgfmathsin@{#3}\ceSdy=\pgfmathresult\p@ \ceSdy=#4\ceSdy
	\pgfmathcos@{#1}\ceSdhx=\pgfmathresult\p@ \ceSdhx=-#2\ceSdhx \advance\ceSdhx by \ceSdx
	\pgfmathsin@{#1}\ceSdhy=\pgfmathresult\p@ \ceSdhy=-#2\ceSdhy \advance\ceSdhy by \ceSdy
	\ceDpHead}
\makeatother
\newcommand{\ceDpAntis}[2]{%
	\global\let\ceSpath\empty
	\foreach \cex/\cel/\cem in {#2}{%
		\pgfmathsetmacro\ceu{\ceDpA+(\cex-1)*\ceDpD}\pgfmathsetmacro\cev{\ceDpR+#1+\cel}\pgfmathsetmacro\cew{\cev-\cem}%
		\xdef\ceSpath{\ceSpath (\ceu:\cev) -- (\ceu:\cew)}}%
	\draw[anti] \ceSpath;}
\newcommand{\ceDpSeams}[1]{%
	\global\let\ceSpath\empty
	\foreach \cex/\cea/\ceb in {#1}{%
		\pgfmathsetmacro\ceu{\ceDpA+(\cex-1)*\ceDpD}\pgfmathsetmacro\cev{\ceDpR+\cea}\pgfmathsetmacro\cew{\ceDpR+\ceb}%
		\xdef\ceSpath{\ceSpath (\ceu:\cev) -- (\ceu:\cew)}}%
	\draw[anti] \ceSpath;}
\newcommand{\ceDpTips}[1]{%
	\global\let\ceSpath\empty \global\let\ceSheads\empty
	\foreach \cex/\cea/\ceb/\cee in {#1}{%
		\pgfmathsetmacro\ceu{\ceDpA+(\cex-1)*\ceDpD}\pgfmathsetmacro\cev{\ceu+\cee*\ceDpD}\pgfmathsetmacro\cef{abs(\cee)}%
		\pgfmathsetmacro\ceya{\ceDpR+\cea}\pgfmathsetmacro\ceyb{\ceya+\cef}%
		\pgfmathsetmacro\ceyd{\ceDpR+\ceb}\pgfmathsetmacro\ceyc{\ceyd-\cef}%
		\xdef\ceSpath{\ceSpath (\ceu:\ceya) -- (\cev:\ceyb) -- (\cev:\ceyc) -- (\ceu:\ceyd)}%
		\ceDpLast{\cev}{\ceyc}{\ceu}{\ceyd}}%
	\draw[ray] \ceSpath; \ceDpFillHeads}
\newcommand{\ceDpBirths}[1]{%
	\global\let\ceSpath\empty \global\let\ceSheads\empty
	\foreach \cea/\ceb/\ceh/\cee/\cen in {#1}{%
		\pgfmathsetmacro\ceu{\ceDpA-\cee*\ceDpD}\pgfmathsetmacro\cev{\ceDpA+(\cen-1-\cee)*\ceDpD-360}%
		\pgfmathsetmacro\cew{\ceDpA+(\cen-1)*\ceDpD}%
		\pgfmathsetmacro\ceya{\ceDpR+\cea}\pgfmathsetmacro\ceyb{\ceya+\cee}\pgfmathsetmacro\ceyh{\ceDpR+\ceh}%
		\pgfmathsetmacro\ceyd{\ceDpR+\ceb}\pgfmathsetmacro\ceyc{\ceyd-\cee}%
		\xdef\ceSpath{\ceSpath (\ceDpA:\ceya) -- (\ceu:\ceyb) -- (\ceu:\ceyh)
			arc[start angle=\ceu,end angle=\cev,radius=\ceyh] -- (\cev:\ceyc) -- (\cew:\ceyd)}%
		\ceDpLast{\cev}{\ceyc}{\cew}{\ceyd}}%
	\draw[ray] \ceSpath; \ceDpFillHeads}
\newcommand{\ceDpDots}[2]{%
	\foreach \cex/\cea/\ceb in {#2}{%
		\global\let\ceSpath\empty
		\pgfmathsetmacro\ceu{\ceDpA+(\cex-1)*\ceDpD}%
		\foreach \cel in {\cea,...,\ceb}{%
			\pgfmathsetmacro\cev{\ceDpR+#1+\cel}\xdef\ceSpath{\ceSpath (\ceu:\cev) -- ++(\ceu:.01pt)}}%
		\draw[line width=.76pt,line cap=round] \ceSpath;}}

%% file: fig-D-7rounds.tex
\newcommand{\ceDrawDSevenRnds}[1]{%
\begin{tikzpicture}[ceDp,ceDpGrey,#1]
\def\ceDpN{15}\def\ceDpD{24.000000}\def\ceDpA{150.000000}\def\ceDpR{6}
\def\ceDpHa{.19608}\def\ceDpHb{.40695}\def\ceDpHc{.14798}\def\ceDpHd{.25897}
\ceDpColour{1}\ceDpRays{0}{3}{1}{2/1/1}
\ceDpAntis{0}{1/2/1}
\ceDpColour{1}\ceDpRays{2.5}{3}{-1}{3/1/1}
\ceDpAntis{2.5}{1/2/1}
\ceDpColour{1}\ceDpRays{5.5}{6}{1}{2/1/4}
\ceDpColour{2}\ceDpRays{5.5}{6}{1}{4/2/3,4/1/3}
\ceDpColour{3}\ceDpRays{5.5}{6}{1}{1/3/2,1/2/2,1/1/2}
\ceDpAntis{5.5}{1/5/4,2/4/3,3/5/3,4/3/2,5/4/2,6/5/2}
\ceDpColour{1}\ceDpRays{11}{6}{-1}{6/1/4}
\ceDpColour{2}\ceDpRays{11}{6}{-1}{1/1/3,1/2/3}
\ceDpColour{3}\ceDpRays{11}{6}{-1}{3/1/2,3/2/2,3/3/2}
\ceDpAntis{11}{1/5/4,2/5/3,3/4/3,4/5/2,5/4/2,6/3/2}
\ceDpColour{1}\ceDpRays{17.8}{10}{1}{2/1/8}
\ceDpColour{2}\ceDpRays{17.8}{10}{1}{4/2/7,4/1/7}
\ceDpColour{3}\ceDpRays{17.8}{10}{1}{7/3/6,7/2/6,7/1/6}
\ceDpColour{4}\ceDpRays{17.8}{10}{1}{1/4/5,1/3/5,1/2/5,1/1/5}
\ceDpAntis{17.8}{1/9/8,2/8/7,3/9/7,4/7/6,5/8/6,6/9/6,7/6/5,8/7/5,9/8/5,10/9/5}
\ceDpColour{1}\ceDpRays{27.3}{10}{-1}{10/1/8}
\ceDpColour{2}\ceDpRays{27.3}{10}{-1}{1/1/7,1/2/7}
\ceDpColour{3}\ceDpRays{27.3}{10}{-1}{3/1/6,3/2/6,3/3/6}
\ceDpColour{4}\ceDpRays{27.3}{10}{-1}{6/1/5,6/2/5,6/3/5,6/4/5}
\ceDpAntis{27.3}{1/9/8,2/9/7,3/8/7,4/9/6,5/8/6,6/7/6,7/9/5,8/8/5,9/7/5,10/6/5}
\ceDpColour{1}\ceDpRays{38.9}{15}{1}{2/1/13}
\ceDpColour{2}\ceDpRays{38.9}{15}{1}{4/2/12,4/1/12}
\ceDpColour{3}\ceDpRays{38.9}{15}{1}{7/3/11,7/2/11,7/1/11}
\ceDpColour{4}\ceDpRays{38.9}{15}{1}{11/4/10,11/3/10,11/2/10,11/1/10}
\ceDpColour{5}\ceDpRays{38.9}{15}{1}{1/5/9,1/4/9,1/3/9,1/2/9,1/1/9}
\ceDpAntis{38.9}{1/14/13,2/13/12,3/14/12,4/12/11,5/13/11,6/14/11,7/11/10,8/12/10,9/13/10,10/14/10,11/10/9,12/11/9,13/12/9,14/13/9,15/14/9}
\ceDpColour{1}\ceDpRays{53.4}{15}{-1}{15/1/13}
\ceDpColour{2}\ceDpRays{53.4}{15}{-1}{1/1/12,1/2/12}
\ceDpColour{3}\ceDpRays{53.4}{15}{-1}{3/1/11,3/2/11,3/3/11}
\ceDpColour{4}\ceDpRays{53.4}{15}{-1}{6/1/10,6/2/10,6/3/10,6/4/10}
\ceDpColour{5}\ceDpRays{53.4}{15}{-1}{10/1/9,10/2/9,10/3/9,10/4/9,10/5/9}
\ceDpAntis{53.4}{1/14/13,2/14/12,3/13/12,4/14/11,5/13/11,6/12/11,7/14/10,8/13/10,9/12/10,10/11/10,11/14/9,12/13/9,13/12/9,14/11/9,15/10/9}
\ceDpSeams{1/3.5/2,2/4.5/1,3/3.5/2}
\ceDpColour{1}\ceDpTips{3/2/3.5/0.1667}
\ceDpColour{2}\ceDpTips{1/1/4.5/0.3333,1/2/3.5/0.1667}
\ceDpSeams{1/6.5/4.5,2/6.5/4.5,3/7.5/3.5}
\ceDpColour{1}\ceDpTips{2/4.5/6.5/-0.1667}
\ceDpColour{2}\ceDpBirths{3.5/7.5/5.1/0.3333/4,4.5/6.5/5.9/0.1667/4}
\ceDpSeams{1/12/10.5,2/13/9.5,3/12/10.5,4/14/8.5,5/13/9.5,6/12/10.5}
\ceDpColour{1}\ceDpTips{6/10.5/12/0.125}
\ceDpColour{2}\ceDpTips{1/9.5/13/0.25,1/10.5/12/0.125}
\ceDpColour{3}\ceDpTips{3/8.5/14/0.375,3/9.5/13/0.25,3/10.5/12/0.125}
\ceDpSeams{1/18.8/16,2/18.8/16,3/19.8/15,4/18.8/16,5/19.8/15,6/20.8/14}
\ceDpColour{1}\ceDpTips{2/16/18.8/-0.125}
\ceDpColour{2}\ceDpTips{4/15/19.8/-0.25,4/16/18.8/-0.125}
\ceDpColour{3}\ceDpBirths{14/20.8/16.6/0.375/7,15/19.8/17.4/0.25/7,16/18.8/18.2/0.125/7}
\ceDpSeams{1/28.3/26.8,2/29.3/25.8,3/28.3/26.8,4/30.3/24.8,5/29.3/25.8,6/28.3/26.8,7/31.3/23.8,8/30.3/24.8,9/29.3/25.8,10/28.3/26.8}
\ceDpColour{1}\ceDpTips{10/26.8/28.3/0.1}
\ceDpColour{2}\ceDpTips{1/25.8/29.3/0.2,1/26.8/28.3/0.1}
\ceDpColour{3}\ceDpTips{3/24.8/30.3/0.3,3/25.8/29.3/0.2,3/26.8/28.3/0.1}
\ceDpColour{4}\ceDpTips{6/23.8/31.3/0.4,6/24.8/30.3/0.3,6/25.8/29.3/0.2,6/26.8/28.3/0.1}
\ceDpSeams{1/39.9/36.3,2/39.9/36.3,3/40.9/35.3,4/39.9/36.3,5/40.9/35.3,6/41.9/34.3,7/39.9/36.3,8/40.9/35.3,9/41.9/34.3,10/42.9/33.3}
\ceDpColour{1}\ceDpTips{2/36.3/39.9/-0.1}
\ceDpColour{2}\ceDpTips{4/35.3/40.9/-0.2,4/36.3/39.9/-0.1}
\ceDpColour{3}\ceDpTips{7/34.3/41.9/-0.3,7/35.3/40.9/-0.2,7/36.3/39.9/-0.1}
\ceDpColour{4}\ceDpBirths{33.3/42.9/36.9/0.4/11,34.3/41.9/37.7/0.3/11,35.3/40.9/38.5/0.2/11,36.3/39.9/39.3/0.1/11}
\ceDpSeams{1/54.4/52.9,2/55.4/51.9,3/54.4/52.9,4/56.4/50.9,5/55.4/51.9,6/54.4/52.9,7/57.4/49.9,8/56.4/50.9,9/55.4/51.9,10/54.4/52.9,11/58.4/48.9,12/57.4/49.9,13/56.4/50.9,14/55.4/51.9,15/54.4/52.9}
\ceDpColour{1}\ceDpTips{15/52.9/54.4/0.0833}
\ceDpColour{2}\ceDpTips{1/51.9/55.4/0.1667,1/52.9/54.4/0.0833}
\ceDpColour{3}\ceDpTips{3/50.9/56.4/0.25,3/51.9/55.4/0.1667,3/52.9/54.4/0.0833}
\ceDpColour{4}\ceDpTips{6/49.9/57.4/0.3333,6/50.9/56.4/0.25,6/51.9/55.4/0.1667,6/52.9/54.4/0.0833}
\ceDpColour{5}\ceDpTips{10/48.9/58.4/0.4167,10/49.9/57.4/0.3333,10/50.9/56.4/0.25,10/51.9/55.4/0.1667,10/52.9/54.4/0.0833}
\begin{scope}[overlay]\clip (0,0) circle (74.65);
\ceDpHeadsfalse
\ceDpSeams{1/71.8/67.4,2/71.8/67.4,3/72.8/66.4,4/71.8/67.4,5/72.8/66.4,6/73.8/65.4,7/71.8/67.4,8/72.8/66.4,9/73.8/65.4,10/74.8/64.4,11/71.8/67.4,12/72.8/66.4,13/73.8/65.4,14/74.8/64.4,15/75.8/63.4}
\ceDpColour{1}\ceDpTips{2/67.4/71.8/-0.0833}
\ceDpColour{2}\ceDpTips{4/66.4/72.8/-0.1667,4/67.4/71.8/-0.0833}
\ceDpColour{3}\ceDpTips{7/65.4/73.8/-0.25,7/66.4/72.8/-0.1667,7/67.4/71.8/-0.0833}
\ceDpColour{4}\ceDpTips{11/64.4/74.8/-0.3333,11/65.4/73.8/-0.25,11/66.4/72.8/-0.1667,11/67.4/71.8/-0.0833}
\ceDpColour{5}\ceDpBirths{63.4/75.8/68/0.4167/16,64.4/74.8/68.8/0.3333/16,65.4/73.8/69.6/0.25/16,66.4/72.8/70.4/0.1667/16,67.4/71.8/71.2/0.0833/16}
\end{scope}
\ceDpDots{0}{1/1/2,2/1/1,3/2/2}
\ceDpDots{2.5}{1/1/2,2/2/2,3/1/1}
\ceDpDots{5.5}{1/1/5,2/1/4,3/2/5,4/1/3,5/2/4,6/3/5}
\ceDpDots{11}{1/1/5,2/2/5,3/1/4,4/3/5,5/2/4,6/1/3}
\ceDpDots{17.8}{1/1/9,2/1/8,3/2/9,4/1/7,5/2/8,6/3/9,7/1/6,8/2/7,9/3/8,10/4/9}
\ceDpDots{27.3}{1/1/9,2/2/9,3/1/8,4/3/9,5/2/8,6/1/7,7/4/9,8/3/8,9/2/7,10/1/6}
\ceDpDots{38.9}{1/1/14,2/1/13,3/2/14,4/1/12,5/2/13,6/3/14,7/1/11,8/2/12,9/3/13,10/4/14,11/1/10,12/2/11,13/3/12,14/4/13,15/5/14}
\ceDpDots{53.4}{1/1/14,2/2/14,3/1/13,4/3/14,5/2/13,6/1/12,7/4/14,8/3/13,9/2/12,10/1/11,11/5/14,12/4/13,13/3/12,14/2/11,15/1/10}
\foreach \cex/\cea/\cej in {1/1/1,2/2/1,3/2/2,4/3/1,5/3/2,6/3/3,7/4/1,8/4/2,9/4/3,10/4/4,11/5/1,12/5/2,13/5/3,14/5/4,15/5/5}{\pgfmathsetmacro\ceu{\ceDpA+(\cex-1)*\ceDpD}\pgfmathsetmacro\cev{\ceu+180}%
	\node[anchor=\cev] at (\ceu:76.15) {$A_{\cea,\cej}$};}
\foreach \cey/\cer in {-0.5/0,3.57/1,7.55/2,14.915/3,20.27/4,34.8/5,40.815/6,66.77/7}{\node[font=\Tiny] at (90:\ceDpR+\cey) {$\cer$};}
\begin{scope}[scale=0.463158]\ceDpLegend[5]{-176}{-136}\end{scope}
\end{tikzpicture}}